\documentclass[11pt,a4paper,reqno]{amsart}
\usepackage[T1]{fontenc}
\usepackage{lmodern,amsmath,amssymb,amsthm}
\usepackage[a4paper,margin=28mm]{geometry}
\usepackage{xcolor,hyperref}
\definecolor{LinkBlue}{HTML}{002FA7}
\definecolor{CitationRed}{HTML}{800020}
\definecolor{UrlGray}{HTML}{304C68}
\hypersetup{colorlinks=true,linkcolor=LinkBlue,citecolor=CitationRed,
  urlcolor=UrlGray,pdftitle={Invariance of log pluricanonical jump loci in families of compact Kähler manifolds},
  pdfauthor={Zhengyu Hu and Kefeng Liu}}
\newtheorem{theorem}{Theorem}[section]
\newtheorem{lemma}[theorem]{Lemma}
\newtheorem{corollary}[theorem]{Corollary}
\newtheorem{proposition}[theorem]{Proposition}
\theoremstyle{definition}
\newtheorem{example}[theorem]{Example}
\newcommand{\X}{\mathcal X}
\newcommand{\B}{\mathcal B}
\newcommand{\OO}{\mathcal O}
\newcommand{\TT}{\mathcal T}
\newcommand{\VV}{\mathcal V}

\newcommand{\Q}{\mathbb Q}
\newcommand{\Z}{\mathbb Z}
\newcommand{\U}{\mathrm U(1)}
\DeclareMathOperator{\Pic}{Pic}
\DeclareMathOperator{\Hom}{Hom}
\DeclareMathOperator{\Supp}{Supp}
\title[Log pluricanonical jump loci]{Invariance of log pluricanonical jump loci\\
 in families of compact K\"ahler manifolds}
\author{Zhengyu Hu}
\address{Mathematical Sciences Research Center, Chongqing University of Technology,
Chongqing 400054, China}
\email{zhengyuhu16@gmail.com}
\author{Kefeng Liu}
\address{Mathematical Sciences Research Center, Chongqing University of Technology,
Chongqing 400054, China}
\email{kefengliu@cqut.edu.cn}
\date{December 1, 2026}
\begin{document}
\begin{abstract}
Let $p\colon\X\to S$ be a smooth proper family of connected compact
K\"ahler manifolds $X_t$ over a connected complex manifold. Let $\B$
be a relative simple normal crossings $\mathbb R$-boundary on $\X$. For an integer $m\ge1$, let $\mathcal D$
be a line bundle of class $m(K_{\X/S}+\B)$ in $\Pic(\X)\otimes\mathbb R$.
For $k\ge1$, let $V_k(t)$ consist of the unitary characters of $X_t$
whose flat line bundles $P$ satisfy $h^0(X_t,\mathcal D_t\otimes P)\ge k$,
where $\mathcal D_t=\mathcal D|_{X_t}$. We prove that parallel transport
along any path from $s$ to $t$ carries $V_k(s)$ onto $V_k(t)$. Moreover,
each $V_k(t)$ is a finite union of translates of complex subtori of
$\Pic^0(X_t)$ by torsion characters.
\end{abstract}
\maketitle

\section{Introduction}

Let $X$ be a compact K\"ahler manifold and $D$ a line bundle on $X$.
As $P$ varies in $\Pic^0(X)$, the number of sections of $D\otimes P$
can jump. We study the jump loci for $D$ of class $m(K_X+B)$
in $\Pic(X)\otimes\mathbb R$, where $B$ is a simple normal crossings
(snc) $\mathbb R$-boundary and $m$ is a positive integer. In a family,
we compare the loci on different fibres by parallel transport.

\noindent\textbf{Set-up ($\dagger$).} Let $p\colon\X\to S$ be a proper holomorphic submersion over a connected
complex manifold with connected compact K\"ahler fibres $X_t$. For a line
bundle $L$ on $\X$, write $L_t=L|_{X_t}$.

Let $\B=\sum_i b_i\B_i$ be a relative snc $\mathbb R$-boundary with
$0\le b_i\le1$. We write $B_t=\B|_{X_t}$. For an open set $U\subset S$, write $\X_U=p^{-1}(U)$.
We write line bundles additively, with $K_{\X/S}$ denoting
$\omega_{\X/S}$. A $\mathbb Q$-linear equivalence of line bundle classes
means an isomorphism after a common positive integral multiple.

The groups $T_t=\Hom(H_1(X_t,\Z),\U)$ form a flat bundle $\TT$ over
$S$. Write $P_{\chi,t}$ for the flat line bundle with character
$\chi\in T_t$. On the identity component this correspondence is an
isomorphism of real tori $T_t^\circ\simeq\Pic^0(X_t)$
\cite[proof of Corollary~1.4]{Wang16}.

\begin{theorem}[Relative jump loci]\label{main}
In Set-up \textup{($\dagger$)}, let $m\ge1$ be an integer and let
$\mathcal D$ be a line bundle on $\X$ such that
$$
 [\mathcal D]=m[K_{\X/S}]
       +\sum_i mb_i[\OO_\X(\B_i)]\quad\text{in }\Pic(\X)\otimes\mathbb R .
$$
For $k\ge1$, set
$$
 \VV^{\mathcal D}_{m,k}(t)=\{\chi\in T_t\mid
 h^0(X_t,\mathcal D_t\otimes P_{\chi,t})\ge k\}.
$$
Then $\VV^{\mathcal D}_{m,k}(t)$ is a finite union of translates of complex
subtori of $\Pic^0(X_t)$ by torsion characters in $T_t$. Parallel transport
along any path from $s$ to $t$ carries $\VV^{\mathcal D}_{m,k}(s)$ onto
$\VV^{\mathcal D}_{m,k}(t)$.
\end{theorem}

For the fibrewise description we use Proposition~\ref{fibre-loci}.
In degree one the proof uses Saito's weight spectral sequence
\cite[Theorem~2]{Saito} and generic vanishing \cite[Theorem~A]{PPS}.
We reduce the higher degrees to degree one as in
\cite[Theorem~3.9]{Shibata}. To compare torsion points across fibres,
we use Lemma~\ref{summand} to realize the twisted sections as a
character summand of an untwisted direct image. By untwisted invariance
\cite[Theorem~1.1]{HL}, this summand has constant rank.

Locally unitary flat twists have parallel fibre characters, so
Theorem~\ref{main} gives constancy for these twists.

\begin{corollary}\label{fixed}
Under the hypotheses of Theorem~\ref{main}, let $P$ be a line bundle on
$\X$ that is unitary flat locally over $S$. Thus each $t\in S$ has a neighbourhood $U$ such that $P|_{\X_U}$ is defined by a character
$\pi_1(\X_U)\to\U$.
Then $h^0(X_t,\mathcal D_t\otimes P_t)$ is constant on $S$.
The direct image $p_*(\mathcal D\otimes P)$ is locally free and its
formation commutes with holomorphic base change. Moreover, for any
$t\in S$ and any Stein neighbourhood $U$ of $t$, each section of
$\mathcal D_t\otimes P_t$ extends to a section of $\mathcal D\otimes P$
on $\X_U$.
\end{corollary}

For $m=1$, Lemma~\ref{summand} and logarithmic Hodge theory \cite{Tim} also give the constancy in Corollary~\ref{fixed}.

A twist can also be absorbed into the adjoint class when it is locally represented by a $\Q$-boundary.

\begin{corollary}\label{A-twist}
In Set-up \textup{($\dagger$)}, let $L$ be a line bundle on $\X$. Suppose
each $s\in S$ has a neighbourhood $U$ and a $\mathbb Q$-boundary $A$ on
$\X_U$ such that $L^{\otimes e}|_{\X_U}\simeq\OO_{\X_U}(eA)$ for some
$e\ge1$ with $eA$ integral. Assume that $\Supp(\B|_{\X_U}+A)$ is
relative snc and that $A$ and $\lfloor\B|_{\X_U}\rfloor$ have no common
component. For $m\ge1$, let
$\mathcal D=\OO_\X(mK_{\X/S}+\lfloor m\B\rfloor)\otimes L$.
Then for each $k\ge1$, the loci $\VV^{\mathcal D}_{m,k}(t)$ are finite
unions of torsion translates of complex subtori of $\Pic^0(X_t)$
and are preserved by parallel transport. If $P$ is a line bundle
on $\X$ that is unitary flat locally over $S$, then
$h^0(X_t,\mathcal D_t\otimes P_t)$ is constant on $S$ and
$p_*(\mathcal D\otimes P)$ is locally free and commutes with
holomorphic base change. For any Stein neighbourhood $U$ of $t$,
each section of $\mathcal D_t\otimes P_t$ extends over $\X_U$.
\end{corollary}

In Example~\ref{ruled} we use Corollary~\ref{A-twist} for a semipositive twist represented by a reduced fixed divisor.

Let $L$ be a line bundle on $\X$ whose restrictions belong to
$\Pic^0(X_t)$. The fibre characters of $L$ define a section $\chi_L$
of $\TT^\circ$. If $\VV^{\mathcal D}_{m,k}\subset\TT$ is the union of
the fibre loci, then
\begin{equation}\label{moving}
 \{t\in S\mid h^0(X_t,\mathcal D_t\otimes L_t)\ge k\}
       =\chi_L^{-1}(\VV^{\mathcal D}_{m,k}).
\end{equation}

Siu conjectured \cite[Conjecture~0.5]{Siu} that a nef twist $L$ on
$\X$ over the unit disc $\Delta$ satisfies
$$
 h^0(X_t,mK_{X_t}+L_t)=h^0(X_0,mK_{X_0}+L_0)
 \qquad(t\in\Delta,\ m\ge1).
$$
Let $E$ be an elliptic curve and let $\Delta$ be a disc about $0$
in $\Pic^0(E)$. Let $L$ be the restriction to $E\times\Delta$ of the
Poincar\'e bundle in \cite[Example~1.1]{BH}. This restriction is nef.\footnote{For a fixed Hermitian form $\omega$,
Siu asks for curvature $\ge-\varepsilon\omega$ on any given compact set
for each $\varepsilon>0$. Let $H$ be a degree-two line bundle on $E$
with a fixed smooth metric $h_H$, pulled back to the total space. For each $k\ge1$, $H+kL$ is generated
by its trivial rank-two direct image on the disc. With quotient metrics, we obtain
$c_1(L,h_k)\ge-c_1(H,h_H)/k$.}
Since $K_E\sim0$, the bundle $mK_E+L_t$ has a section exactly when
$L_t\simeq\OO_E$, that is, at $t=0$. Thus Siu's conjecture fails even for a product family of elliptic
curves. Li and Wang exhibited jumps for powers of the Poincar\'e bundle \cite[Example~5.17]{LiWang}. The second
named author and Wan gave an elliptic curve example for $m=1$ \cite[Remark~8.5]{LiuWan}.

Siu proved invariance of $h^0(X_t,mK_{X_t}+L_t)$ in smooth projective
families when $L$ has a smooth semipositive metric on $\X$
\cite[Corollary~0.2]{Siu}. For K\"ahler total spaces, the second named
author and Wan proved invariance with the additional term
$\lfloor mB_t\rfloor$ when the boundary coefficients are less than one
\cite[Corollary~8.4, with $M=L/m$]{LiuWan}. If the real first Chern class of $L$ vanishes on one fibre, Corollary~\ref{fixed} gives the result.

\begin{corollary}\label{flat}
In Set-up \textup{($\dagger$)}, let $U\subset S$ be a connected open set and let $L$ be
a line bundle on $\X_U$ with a smooth semipositive metric. Suppose that
$c_1(L_s)=0$ in $H^2(X_s,\mathbb R)$ for some $s\in U$. Then
$h^0(X_t,mK_{X_t}+\lfloor mB_t\rfloor+L_t)$ is constant on $U$ for each
$m\ge1$.
\end{corollary}

The second named author and Wan also proved untwisted invariance over a disc with K\"ahler total space \cite[Corollary~1.2]{LiuWan}.
On a fixed fibre, B.~Wang treated the canonical bundle
\cite[Corollary~1.4]{Wang16}, T.~Shibata proved the structure theorem for
projective log canonical pairs \cite[Theorem~1.3]{Shibata}, and J.~Wang
treated compact K\"ahler klt pairs \cite[Theorem~D]{Wang21}.

\smallskip
\noindent\textbf{Conventions.}
For coherent analytic sheaves and proper direct images we refer to
Grauert and Remmert \cite{GR}, and for curvature and K\"ahler Hodge
theory to Demailly \cite[Chapters~V and VI]{Dem}.

\smallskip
\noindent\textbf{AI disclosure.}
The authors led the development of the ideas and proof strategies.
AI tools assisted with parts of the proofs and drafting. The authors
revised the text, verified the results and take responsibility for the manuscript.
\section{Direct summands and jump loci}\label{sec:summands}

For the construction of the character summand we restrict to
$\X_U$, where $U\subset S$ is a coordinate ball.

\begin{lemma}\label{summand}
Let $m$ and $\mathcal D$ be as in Theorem~\ref{main} over $U$. Then, after
shrinking $U$, there are a proper morphism $q\colon Y\to\X_U$ over $U$
and a boundary $\Gamma$ on $Y$ such that the following hold.
\begin{enumerate}
\item[\textup{(i)}] The morphism $Y\to U$ is smooth and proper with
connected K\"ahler fibres. The boundary $\Gamma$ has snc support over $U$,
coefficients in $[0,1]$, and $m\Gamma$ is integral.
\item[\textup{(ii)}] A cyclic group acts on $(Y,\Gamma)$ over $\X_U$.
For some character $\chi$ of this group we have
$$
       \bigl(q_*\OO_Y(m(K_{Y/U}+\Gamma))\bigr)_\chi\simeq\mathcal D .
$$
\item[\textup{(iii)}] For each $t\in U$, let $q_t\colon Y_t\to X_t$ and
$\Gamma_t$ be the restrictions of $q$ and $\Gamma$. The natural restriction map
$$
 \left.\bigl(q_*\OO_Y(m(K_{Y/U}+\Gamma))\bigr)_\chi\right|_{X_t}
 \longrightarrow
 \bigl(q_{t*}\OO_{Y_t}(m(K_{Y_t}+\Gamma_t))\bigr)_\chi
$$
is an isomorphism.
\end{enumerate}
\end{lemma}

\begin{proof}
\emph{Step 1.}
In the finite-dimensional $\mathbb Q$-span of the classes of $\mathcal D$, $K_{\X_U/U}$
and the $\B_i$, the relation in Theorem~\ref{main} is a rational affine
system in the $b_i$. We replace $(b_i)$ by a nearby rational point of
its smallest rational affine space. This fixes $b_i$ whenever
$mb_i\in\Z$. If the point is close enough, we keep $\lfloor m\B\rfloor$, and we obtain $\mathcal D\sim_\Q m(K_{\X_U/U}+\B)$. Thus $\mathcal A:=\mathcal D-mK_{\X_U/U}-\lfloor m\B\rfloor
\sim_\Q\sum_i r_i\B_i$, where $r_i=\{mb_i\}$.
For some $d\ge2$ there is a section $s$ of $d\mathcal A$ with
$\operatorname{div}(s)=\sum_i dr_i\B_i$.

On the quotient projective bundle
$q_0\colon Y_0=\mathbb P_{\X_U}(\OO\oplus\mathcal A)\to\X_U$, let $H$ be
the tautological class. Restricting the tautological quotient to the two summands, we obtain sections $x$ of $H$ and $y$ of $H-q_0^*\mathcal A$.
The boundary on $Y_0$ is
$$
 \Gamma_0=\frac1m\bigl(q_0^*\lfloor m\B\rfloor+
 (m-1)(S_0+S_\infty)+G\bigr),\qquad
 S_0=(x=0),\quad S_\infty=(y=0),
$$
where $G$ is the zero divisor of the global section $x^d+q_0^*s\,y^d$ of
$\OO_{Y_0}(dH)$. Since $K_{Y_0/\X_U}\sim-2H+q_0^*\mathcal A$,
$$
       m(K_{Y_0/U}+\Gamma_0)\sim q_0^*\mathcal D+(d-2)H .
$$
On the chart $y\ne0$ we have the total space of $\mathcal A$. There
$G$ has equation $w^d=-f$ in a local trivialization, where $w=x/y$ and
$f$ represents $s$. For $\zeta$ in the group $\mu_d$ of $d$-th roots
of unity, the action $[x:y]\mapsto[\zeta x:y]$ preserves the equation
of $G$ and hence the boundary $\Gamma_0$.

By the projection formula and the projective bundle formula, we have
$$
 q_{0*}\OO_{Y_0}\bigl(m(K_{Y_0/U}+\Gamma_0)\bigr)
 \simeq \mathcal D\otimes\operatorname{Sym}^{d-2}(\OO\oplus\mathcal A).
$$
For $0\le j\le d-2$, the monomials $x^j y^{d-2-j}$ have distinct
characters. The adjoint linearization shifts them all by a single
character ($q_{0*}\OO_{Y_0}=\OO_{\X_U}$). The monomial $x^{d-2}$
spans $\operatorname{Sym}^{d-2}\OO$. Let $\chi$ be its character for the adjoint linearization. Then
$$
 \bigl(q_{0*}\OO_{Y_0}(m(K_{Y_0/U}+\Gamma_0))\bigr)_\chi
 \simeq\mathcal D.
$$

\emph{Step 2.} We resolve the pencil containing $G$ by separating the
zeros and poles of
$$
 \rho=\frac{x^d}{q_0^*s\,y^d}.
$$
Both supports are contained in $T=S_0+S_\infty+q_0^*\Supp\B$. We blow up
an intersection $D_1\cap D_2\ne\varnothing$ of components of the reduced
total transform of $T$ for which
$$
 \operatorname{ord}_{D_1}(\rho)=a>0,\qquad
 \operatorname{ord}_{D_2}(\rho)=-b<0,\qquad a+b\ \text{is maximal}.
$$
The strict transforms of $D_1$ and $D_2$ are disjoint, and the order
along each exceptional component $E$ is $a-b$. If $E$ intersects a
component $C$ of opposite sign, then before the blowup $C$ intersected
the member of $D_1,D_2$ with the sign of $E$. By maximality,
$$
 |a-b|+|\operatorname{ord}_C(\rho)|
 <\max(a,b)+|\operatorname{ord}_C(\rho)|\le a+b.
$$
Hence each blowup reduces the number of pairs at the maximum. After
finitely many blowups $\pi\colon Y\to Y_0$, the zero and pole supports
are disjoint and the pencil defines a morphism $\rho\colon Y\to\mathbb P^1$.

The centres are strata of divisors with snc support over $U$ and are
invariant under $[x:y]\mapsto[\lambda x:y]$. The action therefore lifts
to $Y$ and preserves each fibre stratum. For $v\in\rho^{-1}(-1)$,
$$
 \rho(\lambda\cdot v)=-\lambda^d.
$$
The derivative at $\lambda=1$ is $-d$, so $\rho^{-1}(-1)$
is smooth over $U$ and transverse to the fibre strata. In particular
it contains no exceptional divisor and equals the strict transform
$\widetilde G$. Let $\Gamma$ be the strict transform of $\Gamma_0$
plus the reduced exceptional divisor. By transversality it has snc
support over $U$. Its coefficients are in $[0,1]$ and $m\Gamma$ is
integral. Since the centres are smooth over $U$, the blowups preserve
smoothness, properness and connected K\"ahler fibres over $U$.
This proves \textup{(i)}.

\emph{Step 3.} Let $q=q_0\pi$. The subgroup $\mu_d$ preserves $\rho=-1$ and hence $\Gamma$. Outside $(x=s=0)$ the map $\pi$ is
an isomorphism, so Hartogs extension across this set of codimension
at least two embeds the $\chi$-summand for $q$ in the summand $\mathcal D$ of
Step~1. A local generator of $\mathcal D$ is represented on $Y_0$ by
a section with zero divisor $(d-2)S_0$. With compatible canonical
divisors we write
$$
 m(K_{Y/U}+\Gamma)=\pi^*m(K_{Y_0/U}+\Gamma_0)+F.
$$
The pullback of the section extends if $F+(d-2)\pi^*S_0\ge0$.

Let $M=\pi^*G-\widetilde G$ be the fixed part of the pencil on $Y$.
After subtracting $M$, the two generators have disjoint zero supports.
Their total zero divisors therefore have coefficientwise minimum $M$.
Bounding this minimum by their convex combination with weights
$(d-1)/d$ and $1/d$, and using $r_i\le m-\lfloor mb_i\rfloor$, we get
$$
 M=\min\{d\pi^*S_0,\pi^*(dS_\infty+q_0^*\operatorname{div}(s))\}
 \le\pi^*C,\qquad
 C=(d-1)S_0+S_\infty+\sum_{b_i>0}(m-\lfloor mb_i\rfloor)q_0^*\B_i.
$$
For the reduced total transform $T_Y$ of $T$ we have
$K_{Y/U}+T_Y=\pi^*(K_{Y_0/U}+T)$ since we blew up strata. Along the
exceptional divisors, both $T_Y$ and $\Gamma$ have coefficient one.
Hence $m(T_Y-\Gamma)$ is the strict transform of
$m(T-\Gamma_0)=C-(d-2)S_0-G$. It follows that
$$
 F+(d-2)\pi^*S_0=(d-2)\widetilde S_0+\pi^*C-\widetilde C-M\ge0,
$$
where the inequality holds because $M$ is exceptional and
$M\le\pi^*C$. Hence the generator lifts. This proves \textup{(ii)}.
The centres are smooth over $U$ and $\widetilde G$ is transverse to
the fibre strata, so we can repeat the calculation on $Y_t$.
There the restriction of $x^{d-2}$ represents the generator.
This proves \textup{(iii)}.
\end{proof}

\begin{proposition}\label{fibre-loci}
Let $g\colon X\to T$ be a holomorphic map from a compact K\"ahler
manifold to a compact complex torus. Let $\Delta$ be an snc
$\Q$-boundary and let $L$ be a line bundle on $X$ such that
$L\sim_\Q m(K_X+\Delta)$ for an integer $m\ge1$. Then for each $k\ge1$,
$$
 V_k(g,L)=\{P\in\Pic^0(T)\mid h^0(X,L+g^*P)\ge k\}
$$
is a finite union of torsion translates of complex subtori.
\end{proposition}

\begin{proof}
By Grauert's semicontinuity theorem for the Poincar\'e family,
$V_k(g,L)$ is a closed analytic subset of $\Pic^0(T)$.

We induct on $\dim T$ for $m=1$. The case of a point is immediate.
For $\dim T>0$, Lemma~\ref{summand} over a point gives a compact
K\"ahler manifold $Z$, a reduced snc divisor $D$ on $Z$ and a
map $q\colon Z\to X$ such that $L$ is a direct summand of
$q_*\OO_Z(K_Z+D)$. Let $f=gq$ and $f_I=f|_{D_I}$, where $D_I$ ranges
over the connected components of the intersections of components of
$D$, including $Z$ for the empty index set.

Since $f$ is proper and K\"ahler, we use Saito's weight spectral sequence \cite[Theorem~2]{Saito} in total degree zero. As $K_T\sim0$, we obtain a filtration of $f_*\OO_Z(K_Z+D)$ whose graded pieces are direct summands of sums of $(f_I)_*\OO_{D_I}(K_{D_I})$. We define
$$
E=\bigcup_{I,\,1\le r\le\dim T}\{P\in\Pic^0(T)\mid H^r(T,(f_I)_*\OO_{D_I}(K_{D_I})\otimes P)\ne0\}.
$$
By generic vanishing and the structure theorem
\cite[Theorem~A and Corollary~17.1]{PPS}, $E$ is a finite union of
torsion translates of proper subtori. Outside $E$, the graded pieces
have no higher cohomology after twisting by $P$, hence neither does
$g_*L\otimes P$, a summand of $f_*\OO_Z(K_Z+D)\otimes P$. By the
projection formula and invariance of Euler characteristic under
$\Pic^0(T)$ twists, $h^0(X,L+g^*P)=\chi(T,g_*L)$ there. Since
$V_k(g,L)$ is closed, it equals $\Pic^0(T)$ if $\chi(T,g_*L)\ge k$,
and is contained in $E$ otherwise.

In the latter case, let $\eta+B$ be a component of $E$, where $\eta$ is torsion and $B$ is a proper subtorus of $\Pic^0(T)$. The dual of the inclusion $B\subset\Pic^0(T)$ is a quotient $h\colon T\to T'$, where $T'=\Pic^0(B)$.
By biduality $B=h^*\Pic^0(T')$, so for $P'\in\Pic^0(T')$ and $P=\eta+h^*P'$ we have
$$
 L+g^*P=(L+g^*\eta)+(h\circ g)^*P'.
$$
Hence
$$
 V_k(g,L)\cap(\eta+B)=\eta+h^*V_k(h\circ g,L+g^*\eta).
$$
Since $g^*\eta$ is torsion, $L+g^*\eta\sim_\Q K_X+\Delta$, and as $\dim T'=\dim B<\dim T$ the right side is a finite union of torsion translates by induction.

Next let $m\ge2$ and $\xi\in V_k(g,L)$. We reduce to $m=1$ (cf.~\cite[Theorem~3.9]{Shibata}) as follows. We pick $\xi_0\in\Pic^0(T)$ with $m\xi_0=\xi$, and after a projective log resolution we can assume
$$
 |L+g^*\xi|=|V|+F,
$$
where $|V|$ is free, $F$ is the fixed part and $\Supp(\Delta+F)$ is snc. On the new model, $\Delta$ is an snc $\Q$-boundary, $L\sim_\Q m(K_X+\Delta)$ and the locus $V_k(g,L)$ is the same. If $\dim|V|=0$, we let $H=0$. Otherwise, let $H\in|V|$ be a general member transverse to the strata of $\Supp(\Delta+F)$. Using the effective negative part $(\Delta-F/m)^-$, we set
$$
 G=\lceil(\Delta-F/m)^-\rceil,\qquad L_0=L-F+(m-1)g^*\xi_0+G.
$$
Because $H+F\sim L+g^*\xi$, we have
$$
 L_0\sim_\Q K_X+\Delta_0,\qquad
 \Delta_0=\Delta-F/m+G+(m-1)H/m.
$$
Note that $\Delta_0$ is an snc $\Q$-boundary by the choice of $G$ and $H$. Since $0\le G\le\lceil F/m\rceil\le F$, we can multiply by the section of $F-G$ and obtain
$$
 V_k(g,L_0)+(m-1)\xi_0\subseteq V_k(g,L).
$$
At $\xi_0$ multiplication is an isomorphism on sections, since $F-G$
is contained in the fixed part of $|L+g^*\xi|$. Hence
$\xi_0\in V_k(g,L_0)$, and the case $m=1$ gives a torsion point $\tau$
and a subtorus $B_0$ with $\xi_0\in\tau+B_0\subseteq V_k(g,L_0)$. As $\xi_0-\tau\in B_0$ and
$m\xi_0=\xi$, the inclusion above yields
$$
 \xi\in(\tau+B_0)+(m-1)\xi_0=m\tau+B_0\subseteq V_k(g,L).
$$
These countably many torsion translates cover $V_k(g,L)$. By the
Baire category theorem, one of them contains a nonempty open subset
of any given irreducible component. The identity principle and
maximality show that the component equals that translate.
\end{proof}

\begin{proof}[Proof of Theorem~\ref{main}]
By Ehresmann's theorem, over a coordinate ball $U\ni t$ we have a
diffeomorphism $\X_U\simeq X_t\times U$ over $U$. Thus a torsion
character $\tau$ on $X_t$ defines a torsion line bundle $P_\tau$
on $\X_U$ with parallel fibre characters. Since
$\mathcal D\otimes P_\tau\sim_\Q\mathcal D$, we apply
Lemma~\ref{summand} to this twist after shrinking $U$. By
\cite[Theorem~1.1]{HL}, $(pq)_*\OO_Y(m(K_{Y/U}+\Gamma))$ is locally
free and commutes with base change. Its $\chi$-summand has fibre
$H^0(X_u,\mathcal D_u\otimes P_{\tau,u})$ at $u\in U$ by
Lemma~\ref{summand}(iii). Since this summand is locally free, its
rank is constant. Covering a path by such neighbourhoods, we see
that parallel transport preserves the torsion points of each jump locus.

On each component $\tau T_t^\circ$ with $\tau$ torsion, the twists are
$\mathcal D_t\otimes P_{\tau,t}\otimes P$ for $P\in\Pic^0(X_t)$.
By the rational approximation in Lemma~\ref{summand}, we have
$$
 \mathcal D_t\otimes P_{\tau,t}\sim_\Q m(K_{X_t}+B'_t)
$$
for an snc $\Q$-boundary $B'_t$. The Albanese map $a_t$ induces
$$
 a_t^*\colon\Pic^0(\operatorname{Alb}(X_t))\xrightarrow{\sim}\Pic^0(X_t).
$$
By Proposition~\ref{fibre-loci} applied to $a_t$ and this line bundle,
the locus on $\tau T_t^\circ$ is a finite union of torsion translates
of complex subtori of $\Pic^0(X_t)$.
Torsion points are dense in each translate. Writing
$T_{t,\mathrm{tors}}$ for the torsion subgroup of $T_t$, we have
$$
 \VV^{\mathcal D}_{m,k}(t)
 =\overline{\VV^{\mathcal D}_{m,k}(t)\cap T_{t,\mathrm{tors}}}
$$
in $T_t$. Parallel transport preserves the torsion subsets and hence
their closures.
\end{proof}

\begin{proof}[Proof of Corollary~\ref{fixed}]
The fibre characters of $P$ are locally parallel, so Theorem~\ref{main}
gives constancy. Grauert's theorem gives local freeness and base change,
and Cartan's Theorem~B extends each fibre section over a Stein
neighbourhood.
\end{proof}

\begin{proof}[Proof of Corollary~\ref{A-twist}]
On $\X_U$ let $\Delta_m=(\lfloor m\B\rfloor+A)/m$. As $A$ and $\lfloor\B\rfloor$ share no component, the coefficient of $\lfloor m\B\rfloor$
along any component of $A$ is at most $m-1$. Hence $\Delta_m$ is a relative snc $\Q$-boundary. Since $L^{\otimes e}|_{\X_U}\simeq\OO_{\X_U}(eA)$, we have
$\mathcal D|_{\X_U}\sim_\Q m(K_{\X_U/U}+\Delta_m)$.
Therefore we can use Theorem~\ref{main} on each $U$ in degree $m$. The rest is the same as in the proof of Corollary~\ref{fixed}.
\end{proof}

\begin{proof}[Proof of Corollary~\ref{flat}]
By parallel transport $c_1(L_t)=0$ in real cohomology for all $t\in U$. Point fibres are immediate. In positive dimension, the integral of the curvature against the $(\dim X_t-1)$-st power of a K\"ahler form is zero. By semipositivity, the curvature vanishes on the fibre, so its kernel contains all vertical tangent vectors. Since the curvature is closed and the fibres are connected, it is pulled back from $U$. Subtracting a local potential on $U$ from the metric weight, we see that $L$ is unitary flat locally over $U$. We now apply Corollary~\ref{fixed}, taking the boundary $\lfloor m\B\rfloor/m$ and $\mathcal D=mK_{\X_U/U}+\lfloor m\B\rfloor$.
\end{proof}

\begin{corollary}[Monodromy]\label{mono}
Under the hypotheses of Theorem~\ref{main}, suppose the monodromy on $H^1(X_t,\Q)$ is
irreducible on each finite-index subgroup of $\pi_1(S,t)$. Then
$\VV^{\mathcal D}_{m,k}(t)\cap T_t^\circ$ is either $T_t^\circ$ or a
finite set of torsion points. All nontorsion $\Pic^0$ twists on all
fibres have the same number of sections in degree $m$.
\end{corollary}
\begin{proof}
By Theorem~\ref{main}, monodromy preserves the locus on $T_t^\circ$.
The image of a maximal translate is a translate of a connected real
subtorus. Its intersections with the finitely many maximal translates
are empty or cosets of closed subgroups of that subtorus. One has
interior, so it contains the image. Applying the same argument to
the inverse, we see that monodromy permutes the maximal translates.

The stabilizer of a maximal translate $\tau H$ preserves the rational
tangent space of $H$ in $H^1(X_t,\Q)$. Since the stabilizer has finite
index, irreducibility gives $H=\{1\}$ or $H=T_t^\circ$. For each $k$,
the locus on $T_t^\circ$ therefore contains all nontorsion characters
or none. Since parallel transport preserves the loci and the orders
of characters, varying $k$ proves the last statement.
\end{proof}

For curves with $\B=0$ and $\deg L_t>0$, Riemann--Roch gives
constancy. Corollary~\ref{flat} handles degree zero, so this settles
the smooth semipositivity question for curves. We now use
Corollary~\ref{A-twist} on a ruled surface.

\begin{example}\label{ruled}
Let $E$ be an elliptic curve and $R\in\Pic^0(E)$ a nontorsion line bundle. On $X=\mathbb P_E(R\oplus R^{-1})$ we take $L=\OO_X(2)$, and the sum $H$ of the two disjoint quotient sections belongs to $|L|$. The flat metrics on $R$ and $R^{-1}$ induce a smooth semipositive metric on $L$. However, $R$ is nontorsion, so only $i=e$ contributes to $H^0(X,eL)=\bigoplus_{i=0}^{2e} H^0(E,R^{\otimes(2i-2e)})$, and therefore $|eL|=\{eH\}$ for $e\ge1$ and $L$ is not semiample. Since $H$ is reduced snc, we can take $A=H$ in Corollary~\ref{A-twist} on the constant family with $\B=0$, and as $K_X+L\sim0$ the jump locus for $m=k=1$ consists of the trivial character.
\end{example}

\section*{Acknowledgments}

The first named author is supported by Overseas High-Level Young Talent Recruitment
Programs and is partially supported by the Chongqing Natural Science Foundation Innovation
and Development Joint Fund CSTB2023NSCQ-LZX0031. The second named author is partially
supported by the National Key Research and Development Program of China (Grant No.\
2024YFA1013201), the Natural Science Foundation of Chongqing (Grant No.\
CSTB2024NSCQ-LZX0040), and the Special Project of Chongqing Municipal Science and Technology
Bureau (Grant No.\ 2025CCZ015).


\begin{thebibliography}{Wang16}
\bibitem[BH22]{BH} C.~Birkar and C.~D.~Hacon, \emph{Variations of generalised
pairs}, \href{https://arxiv.org/abs/2204.10456}{arXiv:2204.10456} (2022).
\bibitem[Dem12]{Dem} J.-P.~Demailly, \emph{Complex analytic and differential
geometry}, \href{https://www-fourier.univ-grenoble-alpes.fr/~demailly/manuscripts/agbook.pdf}{online book} (2012).
\bibitem[GR84]{GR} H.~Grauert and R.~Remmert, \emph{Coherent analytic sheaves},
Grundlehren der mathematischen Wissenschaften, vol.~265, Springer, 1984.
\href{https://doi.org/10.1007/978-3-642-69582-7}{doi:10.1007/978-3-642-69582-7}.
\bibitem[HL26]{HL} Z.~Hu and K.~Liu, \emph{Log plurigenera and minimal models in
families of compact K\"ahler manifolds},
\href{https://arxiv.org/abs/2611.34933v2}{arXiv:2611.34933v2} (2026).
\bibitem[LiWang26]{LiWang} Z.~Li and Z.~Wang, \emph{Invariance of plurigenera for
generalized polarized pairs with abundant nef parts}, Complex Anal.
Synerg. \textbf{12} (2026), Paper No.~2.
\href{https://arxiv.org/abs/2208.08073v1}{arXiv:2208.08073v1}.
\bibitem[LiuWan26]{LiuWan} K.~Liu and X.~Wan, \emph{Invariance of logarithmic
plurigenera and adjoint volumes in K\"ahler families},
\href{https://arxiv.org/abs/2610.26519v1}{arXiv:2610.26519v1}.
\bibitem[PPS17]{PPS} G.~Pareschi, M.~Popa and C.~Schnell,
\emph{Hodge modules on complex tori and generic vanishing for compact
K\"ahler manifolds}, Geom. Topol. \textbf{21} (2017), 2419--2460.
\href{https://doi.org/10.2140/gt.2017.21.2419}{doi:10.2140/gt.2017.21.2419}.
\bibitem[Saito22]{Saito} Morihiko Saito, \emph{Some remarks on decomposition
theorem for proper K\"ahler morphisms}, arXiv preprint
\href{https://arxiv.org/abs/2204.09026v5}{2204.09026v5} (2022).
\bibitem[Shi16]{Shibata} T.~Shibata, \emph{On generic vanishing for
pluricanonical bundles}, Michigan Math. J. \textbf{65} (2016), 873--888.
\href{https://arxiv.org/abs/1507.03294}{arXiv:1507.03294}.
\bibitem[Siu02]{Siu} Y.-T.~Siu, \emph{Extension of twisted pluricanonical
sections with plurisubharmonic weight and invariance of semipositively
twisted plurigenera for manifolds not necessarily of general type}, in
\emph{Complex Geometry}, Springer, Berlin, 2002, 223--277.
\href{https://people.math.harvard.edu/~siu/siu_reprints/siu_grauert_volume_paper.pdf}{Author's reprint}.
\bibitem[Tim87]{Tim} K.~Timmerscheidt, \emph{Mixed Hodge theory for unitary local
systems}, J. Reine Angew. Math. \textbf{379} (1987), 152--171.
\href{https://doi.org/10.1515/crll.1987.379.152}{doi:10.1515/crll.1987.379.152}.
\bibitem[Wang16]{Wang16} B.~Wang, \emph{Torsion points on the cohomology jump
loci of compact K\"ahler manifolds}, Math. Res. Lett. \textbf{23} (2016),
545--563. \href{https://arxiv.org/abs/1312.6619}{arXiv:1312.6619}.
\bibitem[Wang21]{Wang21} J.~Wang, \emph{On the Iitaka conjecture $C_{n,m}$ for
K\"ahler fibre spaces}, Ann. Fac. Sci. Toulouse Math. (6) \textbf{30}
(2021), 813--897. \href{https://doi.org/10.5802/afst.1690}{doi:10.5802/afst.1690}.
\end{thebibliography}
\end{document}